\documentclass[11pt,leqno,oneside,letterpaper]{amsart}

\usepackage[T1]{fontenc}
\usepackage[utf8]{inputenc}
\usepackage{lmodern}
\usepackage{eulervm}
\usepackage{amsmath,amssymb,amsthm,mathtools}
\usepackage[margin=1.15in]{geometry}
\usepackage{xurl}
\usepackage[colorlinks,linkcolor=blue,citecolor=blue]{hyperref}
\usepackage{orcidlink}

\newtheorem{theorem}{Theorem}[section]
\newtheorem{lemma}[theorem]{Lemma}
\newtheorem{corollary}[theorem]{Corollary}
\theoremstyle{remark}

\numberwithin{equation}{section}
\newcommand{\Z}{\mathbb Z}
\newcommand{\Q}{\mathbb Q}
\newcommand{\R}{\mathbb R}
\newcommand{\OK}{\mathcal O_K}
\newcommand{\Ot}{\mathcal O_t}
\newcommand{\Nm}{\operatorname{N}}
\newcommand{\gp}[1]{\langle#1\rangle}

\title[Exceptional units in cubic fields and fields of unit rank two]{Exceptional units in cubic fields\\ and fields of unit rank two}
\author[J.~Lu]{Junyu Lu\,\orcidlink{0009-0001-4973-3198}}
\address{Department of Mathematics, Yang-En University, Quanzhou, Fujian, China, 362014}
\email{jy.lu@outlook.com}
\date{}
\hypersetup{pdftitle={Exceptional units in cubic fields and fields of unit rank two},pdfauthor={Junyu Lu}}

\begin{document}
\begin{abstract}
    An exceptional unit is a unit \(u\) for which \(1-u\) is also a unit. We prove Nagell's conjecture that a totally real non-Galois cubic field has either no exceptional units or one orbit of six under complementation and inversion. A cubic order has more than six exceptional units precisely when it is maximal and its discriminant is \(-23\), \(49\), \(81\), \(169\), or \(361\). We also prove Niklasch's conjecture on primitive exceptional units. In each degree \(3,4,5,6\), infinitely many isomorphism classes of fields of unit rank two have exactly six primitive exceptional units, and only finitely many have more. Finally, we prove Leutbecher and Martinet's conjecture on the Lenstra constant of fields of unit rank at most two. Apart from finitely many isomorphism classes, the Lenstra constant is at most three unless the field contains \(\mathbb Q[\sqrt5]\) or a cubic subfield of discriminant \(49\) or \(-23\).
\end{abstract}
\maketitle

\section{Introduction}\label{sec:intro}

Suppose $K$ is a number field with ring of integers $\OK$. We call an element $\gamma\in K$ \emph{primitive in $K$} if $\Q[\gamma]=K$. A unit $u\in\OK^\times$ is called \emph{exceptional} if $1-u$ is also a unit. The \emph{associates} of an exceptional unit $u$ are $u$ itself and the units obtained from it by repeated complementation $x\mapsto1-x$ and inversion $x\mapsto x^{-1}$. These associates are all exceptional and form the \emph{orbit}
\begin{equation}\label{eq:orbit}
    u,\quad 1-u,\quad u^{-1},\quad (1-u)^{-1},\quad
    1-u^{-1},\quad u(u-1)^{-1}.
\end{equation}
An exceptional unit of degree at least three has six distinct associates~\cite[Lemma~2.1]{Niklasch1995}. All the associates of $u$ generate the same field.

For integers $t$, consider the polynomials
\[
    f_t(X)=X(X-1)(X+t)-1,
\]
which were studied by Ennola~\cite[\S1]{Ennola1991}. For $t\geq3$, write $\theta_t$ for the unique positive root of $f_t(X)$. Set $K_t=\Q[\theta_t]$ and denote its ring of integers by $\Ot$. Since $\theta_t(\theta_t-1)(\theta_t+t)=1$, both $\theta_t$ and $1-\theta_t$ are exceptional units of $\Ot$. For $t\geq3$, the polynomial $f_t$ is irreducible and its discriminant is positive and nonsquare. Thus $K_t$ is a totally real non-Galois cubic field.

Nagell conjectured that if a totally real non-Galois cubic field contains an exceptional unit $u$, then every exceptional unit in the field is an associate of $u$~\cite[\S3]{NagellType1970}~\cite[\S3]{Niklasch1995}. As Ennola~\cite[\S1]{Ennola1991} observed, this is equivalent to saying that the fields $K_t$, $t\geq3$, are pairwise nonisomorphic.


\begin{theorem}\label{thm:main}
    A totally real non-Galois cubic field has either no exceptional units or one orbit of six exceptional units as in~\eqref{eq:orbit}. Equivalently, the fields $K_t$ are pairwise nonisomorphic for integers $t\geq3$.
\end{theorem}


Niklasch~\cite[\S3]{Niklasch1995} stated that the cyclic cubic fields of conductors $7,9,13,19$ have $42,18,12,12$ exceptional units, respectively, and that every other cyclic cubic field has at most six. Martinet suggested that exactly five cubic fields have more than six exceptional units~\cite{Martinet2013Erratum}. For an order $\mathcal R$ in $K$, a unit $u\in\mathcal R^\times$ is exceptional if $1-u\in\mathcal R^\times$. The following corollary identifies these five fields and shows that every proper cubic order has at most six exceptional units.


\begin{corollary}\label{cor:counts}
    Suppose that $K$ is a cubic field with ring of integers $\OK$. If $\OK$ has discriminant $-23$, $49$, $81$, $169$, or $361$, then $\OK$ has $12$, $42$, $18$, $12$, or $12$ exceptional units, respectively. Every proper order in $K$ has either no exceptional units or one orbit of six as in~\eqref{eq:orbit}. The same holds for $\OK$ if its discriminant is outside this list.
\end{corollary}

For a number field of signature $(r_1,r_2)$, where $r_1$ counts real embeddings and $r_2$ counts pairs of complex embeddings, unit rank two means $r_1+r_2=3$. The possible signatures in degrees $d=3,4,5,6$ are therefore $(3,0),(2,1),(1,2),(0,3)$, respectively. Niklasch~\cite[\S3]{Niklasch1997} writes $C_2(d,2)$ for the largest integer $k$ such that infinitely many pairwise nonisomorphic fields of degree $d$ and unit rank two each contain at least $k$ primitive exceptional units. He conjectured that $C_2(d,2)=6$ in each of these degrees~\cite[Conjecture~5.1]{Niklasch1997}.

\begin{theorem}\label{thm:rank-two}
    Up to isomorphism, only finitely many number fields of unit rank two contain more than one orbit of primitive exceptional units in their rings of integers. For each $d\in\{3,4,5,6\}$, infinitely many pairwise nonisomorphic fields of degree $d$ and unit rank two contain exactly six primitive exceptional units. Consequently, $C_2(d,2)=6$ for $d\in\{3,4,5,6\}$.
\end{theorem}

A subset $S\subseteq\OK$ is \emph{exceptional} if $a-b\in\OK^\times$ for all distinct $a,b\in S$. The \emph{Lenstra constant} $M(K)$ is the greatest possible cardinality of an exceptional subset of $\OK$~\cite[\S1]{Lenstra1977}. For any nonzero prime ideal $\mathfrak p$ of $\OK$, distinct elements of an exceptional set have distinct residues modulo $\mathfrak p$, so the set has at most $|\OK/\mathfrak p|$ elements. The next theorem proves the conjecture of Leutbecher and Martinet~\cite[Conjecture~6.1.7]{LeutbecherMartinet1982}.

\begin{theorem}\label{thm:lenstra}
    Write $F_{49}$ and $F_{-23}$ for the cubic fields of discriminants $49$ and $-23$, respectively. For all but finitely many isomorphism classes of number fields $K$ of unit rank at most two, the Lenstra constant $M(K)$ satisfies
    \[
        \begin{aligned}
            M(K) & =7,    &  & \text{if }F_{49}\subseteq K;     \\
            M(K) & =5,    &  & \text{if }F_{-23}\subseteq K;    \\
            M(K) & =4,    &  & \text{if }\Q[\sqrt5]\subseteq K; \\
            M(K) & \leq3, &  & \text{otherwise.}
        \end{aligned}
    \]
\end{theorem}

\noindent  Here each inclusion denotes the existence of a $\Q$-embedding into $K$.


\subsection*{Organization of the article}
Section~\ref{sec:lattice} parametrizes the orbits of exceptional units in a totally real non-Galois cubic field $K$ by the integers $t\geq3$ for which $K\simeq K_t$. In Section~\ref{sec:comparison}, we compare the logarithmic unit lattices and show that distinct parameters yield nonisomorphic fields, proving Theorem~\ref{thm:main}. Section~\ref{sec:orders} classifies the cubic orders with more than six exceptional units and determines the possible indices of orders in $K_t$ that contain an exceptional unit. Sections~\ref{sec:rank-two} and~\ref{sec:lenstra} both use Lemma~\ref{lem:nearest-power} to compare two exceptional units. In Section~\ref{sec:rank-two}, a regulator estimate and a height bound for the ordinary unit equation rule out a second primitive orbit outside finitely many field classes of unit rank two. An infinite family in each degree $3,4,5,6$ then gives Niklasch's conjecture. In Section~\ref{sec:lenstra}, the height comparison follows from the fact that the difference of two distinct elements of an exceptional set has norm $\pm1$. We then descend to proper subfields to prove Leutbecher and Martinet's conjecture on the Lenstra constant.

\section{Normalization and the logarithmic lattice}\label{sec:lattice}

Fix an exceptional unit $u$ of a cubic field $K$. Neither of the rational units $\pm1$ is exceptional. Thus $u\notin\Q$, and the tower law gives $\Q[u]=K$. We write $\Nm=\Nm_{K/\Q}$ for the field norm. The \emph{norm pair} $(a,b)=(\Nm(u),\Nm(1-u))$ determines two values of the monic minimal polynomial $\mu_u(X)$ of $u$, namely, $\mu_u(0)=-a$ and $\mu_u(1)=b$. We use these values to recover Ennola's two families of defining polynomials~\cite[\S1]{Ennola1991}.

Complementation sends $(a,b)$ to $(b,a)$, and inversion sends it to $(a,-ab)$, since $1-u^{-1}=(u-1)/u$, $\Nm(-1)=-1$ and $a,b\in\{\pm1\}$. Both operations fix $(-1,-1)$. If one associate has pair $(-1,-1)$, all six do. Otherwise complementation exchanges the associates with pairs $(1,-1)$ and $(-1,1)$, and inversion exchanges those with pairs $(1,-1)$ and $(1,1)$. Since both operations are bijections, the three norm pairs occur equally often, that is, twice each.

Suppose first that $u$ has norm pair $(-1,-1)$. Write $n\in\Z$ for the coefficient of $X^2$ in $\mu_u(X)$. The values $\mu_u(0)=1$ and $\mu_u(1)=-1$ give $g_n(X)=-\mu_u(-X)=X^3-nX^2-(n+3)X-1$, the minimal polynomial of $-u$. Its square discriminant $(n^2+3n+9)^2$ shows that $K$ is cyclic. The polynomials $g_n(X)$ are known as Shanks's cubic polynomials~\cite[\S1]{Shanks1974}, and the fields generated by their roots are called \emph{simplest cubic fields}~\cite[\S1]{hoshi}. For integers $n\geq-1$, Vukusic and Ziegler~\cite[Theorem~1]{vukusicziegler2022} classify, in particular, the solutions of $x+y=1$ in units of the order $\Z[u]$.

Now suppose that $u$ does not have norm pair $(-1,-1)$. Choose one of the two associates with norm pair $(1,-1)$ and, after renaming if necessary, denote it by $u$. Its monic minimal polynomial $\mu_u(X)$ satisfies $\mu_u(0)=\mu_u(1)=-1$. The monic cubic $\mu_u(X)+1$ is therefore divisible by $X(X-1)$. The quotient is monic and linear, giving $\mu_u(X)=f_t(X)$ for some $t\in\Z$. The other associate with this pair is $(1-u^{-1})^{-1}=u/(u-1)$. Indeed, $\Nm(u-1)=-\Nm(1-u)=1$ gives $\Nm(u/(u-1))=1$, and $1-u/(u-1)=(1-u)^{-1}$ has norm $-1$. The identity $(X-1)^3f_{-t-3}(X/(X-1))=-f_t(X)$ shows that $u/(u-1)$ is a root of $f_{-t-3}(X)$. Note that exactly one of $t$ and $-t-3$ is at least $-1$. The orbit therefore determines a unique parameter $t\geq -1$. Conversely, the only possible rational roots of $f_t$ are $\pm1$. Since $f_t(1)=-1$ and $f_t(-1)=2t-3\ne0$ for integral $t$, the cubic is irreducible. Its roots have norm pair $(1,-1)$ because $f_t(0)=f_t(1)=-1$.

Computing the discriminant of $f_t(X)$ gives
\begin{equation}\label{eq:cubic-disc}
    \operatorname{disc}_X(f_t(X))=\Delta(t),\qquad
    \text{where }\Delta(T)=(T^2+3T-1)^2-32.
\end{equation}
For $t=-1,0,1,2$, the discriminants are $-23,-31,-23,49$, respectively. For $t\geq3$, we have $t^2+3t-1\geq17$, so the consecutive squares $(t^2+3t-2)^2$ and $(t^2+3t-1)^2$ differ by at least $33$. Thus $\Delta(t)$ lies strictly between them. Among the integers $t\geq-1$, precisely those with $t\geq3$ therefore give totally real non-Galois cubic fields.

Fix a totally real non-Galois cubic field $K$. For each integer $t\geq3$, $K$ contains a root of $f_t(X)$ if and only if $K\simeq K_t$. The field $K$ contains at most one root of each $f_t(X)$, since two roots would give the third and make $K/\Q$ Galois. Thus the exceptional orbits in $K$ correspond bijectively to the integers $t\geq3$ for which $K\simeq K_t$ (see also~\cite[\S1]{Ennola1991}). This proves the equivalence part of Theorem~\ref{thm:main}, and it remains to show that for integers $s>t\geq3$, the fields $K_s$ and $K_t$ are not isomorphic.

Fix an integer $t\geq3$. To bound the conjugates of $\theta_t$ and $\theta_t-1$, we first locate the roots of $f_t(X)$. The polynomial changes sign on each of the intervals $(-t,1-t)$, $(-1/t,0)$ and $(1,1+1/t)$. Write the three roots in increasing order as $-v,-\beta,1+w$. Then $\theta_t=1+w$ is the unique positive root, $t-1<v<t$ and $0<\beta,w<1/t$. In Louboutin's notation with $l=t$, the roots $-v,-\beta,1+w$ are $\varepsilon_l,\varepsilon_l',\varepsilon_l''$, respectively~\cite[\S1]{Louboutin2017}. Substituting $-\beta$ and $1+w$ into $f_t(X)=0$ gives
\begin{equation}\label{eq:smallroots}
    \beta(1+\beta)(t-\beta)=1,\qquad w(1+w)(t+1+w)=1.
\end{equation}
For each fixed integer $t\geq3$, the functions $x\mapsto x(1+x)(t-x)$ and $x\mapsto x(1+x)(t+1+x)$ increase strictly on $[0,1/t]$. By~\eqref{eq:smallroots}, they take the value $1$ at $\beta$ and $w$, respectively. When $t$ increases, each new solution lies in the old interval. At this solution the corresponding function for the smaller parameter has value less than $1$. Thus both $\beta$ and $w$ decrease strictly with $t$. At $x=1/(2t)$, both functions have value less than $1$. It follows that $\beta,w>1/(2t)$.

For the fixed integer $t$, define
\begin{equation}\label{eq:root-logs}
    \begin{aligned}
        A_t & =\log\theta_t=\log(1+w), & B_t & =-\log w,       & L_t & =-\log\beta, \\
        D_t & =\log(1+v),              & E_t & =\log(1+\beta).
    \end{aligned}
\end{equation}
We omit the subscript when the parameter is fixed. Taking norms of $\theta_t$ and $\theta_t-1$ and then taking logarithms gives
\begin{equation}\label{eq:root-norms}
    \begin{aligned}
        v\beta(1+w)     & =1, & L & =\log v+A, \\
        (1+v)(1+\beta)w & =1, & B & =D+E.
    \end{aligned}
\end{equation}
Using the bounds for $v,\beta,w$ and the inequalities $x/(1+x)\leq\log(1+x)<x$ for $x>0$, we get
\begin{equation}\label{eq:logbounds}
    \frac{1}{3t}<A,E<\frac1t,\qquad
    \log t<L,D<\log(t+1),\qquad \log t<B<\log t+\frac2t.
\end{equation}
To see the upper bound on $L$, use $\beta^{-1}=(1+\beta)(t-\beta)<t+1$. By~\eqref{eq:root-norms}, $B=D+E<\log(t+1)+1/t<\log t+2/t$.

We number the three real embeddings $\sigma_{t,1},\sigma_{t,2},\sigma_{t,3}:K_t\hookrightarrow\R$ in increasing order of their values at $\theta_t$. In the Minkowski embedding $\iota_t(x)=(\sigma_{t,1}(x),\sigma_{t,2}(x),\sigma_{t,3}(x))$, we use this order for every $x\in K_t$. In particular,
\[
    \iota_t(\theta_t)=(-v,-\beta,1+w),\qquad \iota_t(\theta_t-1)=(-v-1,-\beta-1,w).
\]

To compare the unit lattices for different parameters $t$, we take logarithms of the absolute values of the ordered Minkowski coordinates. For $u\in\Ot^\times$, write
\[
    \Lambda_t(u)=\bigl(\log|\sigma_{t,1}(u)|,\log|\sigma_{t,2}(u)|,\log|\sigma_{t,3}(u)|\bigr).
\]
Since the coordinates sum to $\log|\Nm_{K_t/\Q}(u)|=0$, $\Lambda_t(u)$ lies in the plane $V\subset\R^3$ of triples with sum zero. In particular, $\Lambda_t(\theta_t)=(\log v,-L,A)$ and $\Lambda_t(\theta_t-1)=(D,E,-B)$. Write $\mathbf e_1,\mathbf e_2,\mathbf e_3$ for the standard basis vectors of $\R^3$. In the ordered basis $(\mathbf e_1-\mathbf e_2,\mathbf e_1-\mathbf e_3)$ of $V$, a triple $(x_1,x_2,x_3)\in V$ has coordinates $(-x_2,-x_3)$. The coordinate columns of these two logarithmic vectors form the matrix
\begin{equation}\label{eq:matrix}
    U_t=\begin{pmatrix}L&-E\\-A&B\end{pmatrix}.
\end{equation}
By~\eqref{eq:root-norms} and~\eqref{eq:matrix}, we have $\det U_t=LB-AE=LD+E\log v>(\log t)^2$, where the inequality follows from~\eqref{eq:logbounds}. The subgroup $\gp{-1,\theta_t,\theta_t-1}$ has regulator $R_t=\det U_t$. Write $j_t=[\Ot^\times:\gp{-1,\theta_t,\theta_t-1}]$ for its index. In these coordinates, the full logarithmic unit lattice $\Lambda_t(\Ot^\times)$ has covolume $R_{K_t}$, the field regulator. Since $\ker\Lambda_t=\{\pm1\}$, the columns of $U_t$ generate a sublattice of index $j_t$, giving $R_t=j_tR_{K_t}$. We use $I$ for the $2\times2$ identity matrix and $\|\cdot\|_\infty$ for the maximum absolute row sum norm.

\begin{lemma}\label{lem:regulator}
    For integers $t\geq3$, the subgroup regulator $R_t$ increases strictly with $t$, and
    \begin{equation}\label{eq:matrixbounds}
        (\log t)^2<R_t<(\log t+2/t)^2,\qquad
        \|U_t-(\log t)I\|_\infty<3/t,\qquad \|U_t^{-1}\|_\infty<2/\log t .
    \end{equation}
    For integers $t>500$, we have $j_t<R_t<1.01(\log t)^2$. For every integer $t\geq3$, we have $j_t\leq t/3$.
\end{lemma}
\begin{proof}
    Since $\beta$ and $w$ decrease strictly with $t$, $L$ and $B$ increase, and $A$ and $E$ decrease. Hence $R_t=LB-AE$ increases strictly. Since $R_t=LD+E\log v$ and $E\log v>0$, equation~\eqref{eq:logbounds} gives $R_t>(\log t)^2$. The upper bound follows from $R_t<LB$ and~\eqref{eq:logbounds}. Applying~\eqref{eq:logbounds} to each row gives the bound for $U_t-(\log t)I$. For $U_t^{-1}$ the two row sums are $(B+E)/R_t$ and $(L+A)/R_t$. Both numerators are less than $\log t+3/t<2\log t$, and $R_t>(\log t)^2$ gives the stated bound.

    To bound $j_t$, we use $j_t=R_t/R_{K_t}$. The exceptional set $\{0,1,\theta_t\}$ gives $M(K_t)\geq3$. The smallest totally real cubic discriminant is $49$, and the unique field of that discriminant is cyclic~\cite[\S B.4]{Cohen1993}. Since $K_t$ is non-Galois, its discriminant exceeds $49$. It follows that Martinet's theorem~\cite{Martinet2013Erratum} gives $M(K_t)\leq3$. Thus $M(K_t)=3$. By Leutbecher and Martinet~\cite[Remark~4.3.2]{LeutbecherMartinet1982}, the smallest discriminant of a totally real non-Galois cubic field with Lenstra constant $3$ is $257$. Hence $\operatorname{disc}(K_t)\geq257$. By Cusick's bound~\cite[Theorem~1]{CusickRegulators1984}, $R_{K_t}\geq\frac1{16}\log^2(257/4)>1$, giving $j_t<R_t$.

    For integers $t>500$, the bound $\log t>\log 500>6$ gives $2/(t\log t)<1/1500$. Hence
    \[
        (\log t+2/t)^2<\left(1+1/1500\right)^2(\log t)^2<1.01(\log t)^2.
    \]
    Since the function $x\mapsto(\log x)^2/x$ decreases for real $x>e^2$ and $1.01(\log 500)^2/500<1/3$, we also have $1.01(\log t)^2<t/3$.

    For $3\leq t\leq500$, Ennola proved that $j_t=1$~\cite[Theorem~4.1(iv)]{Ennola1991}, which gives the remaining cases of $j_t\leq t/3$.
\end{proof}

Ennola conjectured that $j_t=1$ for every $t\geq3$. He observed that $R_t$ increases with $t$, so his conjecture would imply Nagell's~\cite[Conjecture~4.1 and the following paragraph]{Ennola1991}. Louboutin gives the larger range $3\leq t\leq5\cdot10^7$ for $j_t=1$~\cite[Theorem~1]{Louboutin2017}. We shall need only Ennola's range $3\leq t\leq500$. The next section treats the possibility that the distinguished units generate a proper subgroup.

\section{Proof of Nagell's conjecture}\label{sec:comparison}

Suppose that $t$ and $s$ are integers with $3\leq t<s$ and that there is an isomorphism $\varphi:K_s\to K_t$. We use $v,\beta,w$ and the unsubscripted logarithms for the parameter $t$ as in the last section. Composing the three real embeddings of $K_t$ with $\varphi$ gives the three real embeddings of $K_s$. Hence a single coordinate permutation sends $\iota_s(x)$ to $\iota_t(\varphi(x))$ for every $x\in K_s$. Write $P$ for the matrix of this permutation on $V$ with respect to the ordered basis $(\mathbf e_1-\mathbf e_2,\mathbf e_1-\mathbf e_3)$. The same coordinate permutation sends $\Lambda_s(u)$ to $\Lambda_t(\varphi(u))$ for every unit $u$ of $K_s$. In particular, the columns of $PU_s$ lie in the full logarithmic unit lattice of $K_t$. Each column of $P$ or $P^{-1}$ gives the coordinates of a difference $\mathbf e_i-\mathbf e_k$ in the chosen basis, where $i,k\in\{1,2,3\}$ are distinct. These coordinates belong to $\{-1,0,1\}$, so both matrices are integral and each absolute row sum is at most $2$.

We multiply $PU_s$ on the right by $P^{-1}$ to use the bound $\|U_s-(\log s)I\|_\infty<3/s$ from~\eqref{eq:matrixbounds}. Indeed, $PU_sP^{-1}-(\log s)I=P(U_s-(\log s)I)P^{-1}$. The columns of $PU_sP^{-1}$ still lie in the full logarithmic unit lattice of $K_t$, since $P^{-1}$ has integral entries. Set $J=U_t^{-1}P(U_s-(\log s)I)P^{-1}$. Write $Q$ for the coordinate matrix of the columns of $PU_sP^{-1}$ in the basis formed by the columns of $U_t$. Then
\begin{equation}\label{eq:comparison}
    Q = U_t^{-1}PU_sP^{-1}=(\log s)U_t^{-1}+J, \qquad   \|J\|_\infty < \frac{2}{\log t}\cdot2\cdot\frac{3}{s}\cdot2=\frac{24}{s\log t}.
\end{equation}
The estimate for $J$ follows by submultiplicativity from~\eqref{eq:matrixbounds} and $\|P\|_\infty,\|P^{-1}\|_\infty\leq2$. The lattice $U_t\Z^2$ has index $j_t$ in the full logarithmic unit lattice. For each column $\mathbf c$ of $PU_sP^{-1}$, we therefore have $j_t\mathbf c\in U_t\Z^2$. Thus $j_tU_t^{-1}\mathbf c\in\Z^2$. These integral vectors are precisely the columns of $j_tQ$. For $i,k\in\{1,2\}$, write $Q_{ik}$ and $J_{ik}$ for the entries in row $i$ and column $k$ of $Q$ and $J$, respectively.

For $t=3,4$, we use the logarithms in~\eqref{eq:root-logs} to bound $R_t/A_t$ and hence to estimate $Q_{21}$ in Lemma~\ref{lem:separation}. For $t=3$, we also need $E_3/A_3$ in the proof of Theorem~\ref{thm:main}. Since $R_t$ increases and $A$ decreases, $R_t/A$ increases. Substitution in~\eqref{eq:smallroots} gives
\begin{equation}\label{eq:small-intervals}
    \begin{aligned}
        0.286<\beta<0.287,\quad 0.198<w<0.199 & \qquad (t=3), \\
        0.217<\beta<0.218,\quad 0.166<w<0.167 & \qquad (t=4).
    \end{aligned}
\end{equation}
For $x>1$, set $z=(x-1)/(x+1)$. Integrating the geometric series for $2/(1-y^2)$ from $0$ to $z$ and bounding the tail gives
\begin{equation}\label{eq:log-series}
    0<\log x-2\sum_{r=0}^{19}\frac{z^{2r+1}}{2r+1}
    \leq\frac{2z^{41}}{41(1-z^2)}.
\end{equation}
Applying~\eqref{eq:log-series} to $1+w$, $1+\beta$, $1/w$ and $1/\beta$ at the endpoints in~\eqref{eq:small-intervals}, we find from $R_t/A=LB/A-E$ that
\begin{equation}\label{eq:smallbounds}
    10.8<R_3/A_3<11,\quad 17.4<R_4/A_4<18,\quad 1.37<E_3/A_3<1.40.
\end{equation}

\begin{lemma}\label{lem:separation}
    Suppose $t$ and $s$ are integers with $3\leq t<s$. If $K_t\simeq K_s$, then $s>500t$.
\end{lemma}
\begin{proof}
    If $s\leq500$, the equalities $j_t=j_s=1$ imply that $R_t$ and $R_s$ both equal the regulator of the same field. This contradicts $R_t<R_s$ from Lemma~\ref{lem:regulator}. Suppose then that $500<s\leq500t$. For $t=3,4$, the bounds in~\eqref{eq:smallbounds} give $10.8<R_t/A<18$. Since $6<\log s<8$ and $|J_{21}|<0.044$, equation~\eqref{eq:comparison} gives
    \[
        0<\frac{6}{18}-0.044<Q_{21}=\frac{\log s}{R_t/A}+J_{21}<\frac{8}{10.8}+0.044<1.
    \]
    But $j_t=1$, so $Q_{21}$ is an integer, a contradiction.

    For $t\geq5$, we show that $Q$ is a scalar matrix. Since $j_tQ$ has integral entries, it suffices to show that $j_t|Q_{12}|$, $j_t|Q_{21}|$ and $j_t|Q_{11}-Q_{22}|$ are all less than one. Set $\nu_t=(t+1)/(t(t-1))$. The sum of the roots gives $\beta-w=t-v$, and $f_t(-v)=0$ gives $t-v=1/(v(v+1))$. Since $w^{-1}=(1+\beta)(1+v)$ by~\eqref{eq:root-norms}, we have
    \[
        0<\frac{\beta-w}{w}=\frac{1+\beta}{v}<\frac{1+1/t}{t-1}=\nu_t.
    \]
    Hence $0<B-L=\log(\beta/w)=\log(1+(1+\beta)/v)<\nu_t$. Also $0<A,E<1/t<\nu_t$ by~\eqref{eq:logbounds}. The off-diagonal entries of $U_t^{-1}$ are $E/R_t$ and $A/R_t$, and the diagonal entries differ by $(B-L)/R_t$. For the diagonal difference in $J$, we have $|J_{11}-J_{22}|\leq|J_{11}|+|J_{22}|<48/(s\log t)$. By~\eqref{eq:comparison}, each of the three integers $j_tQ_{12},j_tQ_{21},j_t(Q_{11}-Q_{22})$ therefore has absolute value less than
    \begin{equation}\label{eq:entry-bound}
        \frac{j_t \nu_t\log s}{R_t}+\frac{48j_t}{s\log t}.
    \end{equation}
    For integers $t$ with $5\leq t\leq500$, we have $j_t=1$, $\nu_t\leq0.3$ and $\log s\leq\log t+\log500$. Since $(x+\log500)/x^2$ decreases for $x>0$ and $\log t>1.6$, the sum in~\eqref{eq:entry-bound} is less than $0.3(1.6+6.22)/1.6^2+48/(500\cdot1.6)<1$. For integers $t>500$, we have $j_t/R_t<1$, $j_t<1.01(\log t)^2$, $\nu_t<1.01/t$ and $\log s<2\log t$. The two terms in~\eqref{eq:entry-bound} are then less than $2.02(\log t)/t$ and $48.48(\log t)/s$, respectively. Since $s>t$ and $(\log t)/t$ decreases in this range, their sum is less than $50.5(\log t)/t<1$.

    The three integers therefore vanish. Since $j_t>0$, we have $Q_{12}=Q_{21}=0$ and $Q_{11}=Q_{22}$. Hence $Q=Q_{11}I$, with $Q_{11}\ne0$ since $Q$ is invertible. By~\eqref{eq:comparison},
    \[
        PU_sP^{-1}=Q_{11}U_t.
    \]
    To rule out this equality, we use a quantity that is invariant under conjugation and nonzero scalar multiplication and decreases strictly along the matrices $U_t$. For a $2\times2$ matrix $U$ of nonzero trace, define
    \[
        \Phi(U)=1-\frac{4\det U}{(\operatorname{tr}U)^2}.
    \]
    Conjugation preserves both trace and determinant. The matrix $Q_{11}U_t$ has trace $Q_{11}\operatorname{tr}U_t$ and determinant $Q_{11}^2\det U_t$. Hence $\Phi(U_s)=\Phi(U_t)$. Since $\operatorname{tr}U_t=B+L$ and $\det U_t=LB-AE$, we have
    \[
        \Phi(U_t)=\frac{(B-L)^2+4AE}{(B+L)^2}.
    \]
    As $t$ increases through the integers, $v$ increases because $t-1<v<t$, and $\beta$ decreases. Thus $B-L=\log(1+(1+\beta)/v)$ is positive and decreases. The product $AE$ also decreases, and $B+L$ increases. Since $s>t$, we obtain $\Phi(U_s)<\Phi(U_t)$, a contradiction.
\end{proof}

\begin{proof}[Proof of Theorem~\ref{thm:main}]
    Now suppose that for some integers $s>t\geq3$ there is an isomorphism $\varphi:K_s\to K_t$, and take $Q,J$ as in~\eqref{eq:comparison}. By Lemma~\ref{lem:separation}, $s>500t$. Write $F\subset\R$ for the splitting field of $f_t(X)$. Set $p=j_tQ_{12}$ and $q=j_tQ_{21}$. In $pA-qE$, the terms involving $\log s$ in~\eqref{eq:comparison} cancel. To use this cancellation in a norm estimate, set
    \[
        \xi=\frac{\theta_t^p}{(1+\beta)^q}>0.
    \]
    The exponents $p$ and $q$ are integers since $j_tQ$ has integral entries. The off-diagonal entries of~\eqref{eq:comparison} give $p-j_tE\log s/R_t=j_tJ_{12}$ and $q-j_tA\log s/R_t=j_tJ_{21}$. To estimate $\log\xi=pA-qE$, multiply the first identity by $A$ and subtract $E$ times the second. We obtain
    \[
        \log\xi = A\left(p-\frac{j_tE\log s}{R_t}\right)-E\left(q-\frac{j_tA\log s}{R_t}\right) = j_t(AJ_{12}-EJ_{21}).
    \]
    By the triangle inequality, $|\log\xi|\leq j_t(A|J_{12}|+E|J_{21}|)$. The bound on $\|J\|_\infty$ in~\eqref{eq:comparison} therefore gives
    \[
        |\log\xi|<\frac{24j_t(A+E)}{s\log t}<\frac{48j_t}{ts\log t}<\frac{15}{s},
    \]
    where $48j_t/(t\log t)\leq16/\log 3<15$ by $j_t\leq t/3$. Since $s>1500$, we obtain
    \begin{equation}\label{eq:small-factor}
        |\xi-1|\leq e^{|\log\xi|}|\log\xi|<16/s.
    \end{equation}

    The same estimate in~\eqref{eq:comparison} gives
    \begin{equation}\label{eq:exponents}
        \max\left\{\left|p-\frac{j_tE\log s}{R_t}\right|,\ \left|q-\frac{j_tA\log s}{R_t}\right|\right\}<\frac{24j_t}{s\log t}<0.015,
    \end{equation}
    where the last inequality uses $s>500t$ and $j_t\leq t/3$. By~\eqref{eq:matrixbounds}, $R_t<4(\log t)^2$, since $2/t<\log t$. Together with~\eqref{eq:logbounds} and $\log s>\log t$, this shows that $(E\log s)/R_t$ and $(A\log s)/R_t$ both exceed $1/(12t\log t)$. Since $s>500t$, this lower bound exceeds $24/(s\log t)$. Hence $p$ and $q$ are positive integers.

    Since $-\beta$ is a conjugate of $\theta_t$, $1+\beta$ is a conjugate of the unit $1-\theta_t$. Hence $\xi$ is a unit of $F$. We claim that $\xi\ne1$. Since $K_t$ is cubic and non-Galois, $\operatorname{Gal}(F/\Q)=\mathfrak{S}_3$. If $\theta_t^p=(1+\beta)^q$, the transposition fixing $-\beta$ and interchanging $\theta_t$ and $-v$ would give $(-v)^p=(1+\beta)^q$ as well. This is impossible since $v>\theta_t>0$ and $p>0$.

    Composing the six automorphisms of $F/\Q$ with the inclusion into $\R$ gives all embeddings $\sigma:F\hookrightarrow\R$. Since $\xi-1$ is a nonzero algebraic integer, $1\leq|\Nm_{F/\Q}(\xi-1)|=\prod_\sigma|\sigma(\xi)-1|$. By~\eqref{eq:small-factor}, the inclusion contributes a factor less than $16/s$. For a unit $\eta$ of $F$, write
    \begin{equation}
        \label{eq:relheight}
        H_F(\eta)=\prod_\sigma\max\{1,|\sigma(\eta)|\}
    \end{equation}
    for its relative multiplicative height. By $|x-1|\leq2\max\{1,|x|\}$, the product of the remaining five factors of $|\Nm_{F/\Q}(\xi-1)|$ is at most $2^5H_F(\xi)$.

    Of the three conjugates $-v,-\beta,\theta_t$ of $\theta_t$, only $-v$ and $\theta_t$ have absolute value greater than $1$. Each conjugate is the image of $\theta_t$ under two of the six embeddings of $F$. Since $v\beta\theta_t=1$ by~\eqref{eq:root-norms}, we obtain $H_F(\theta_t)=(v\theta_t)^2=\beta^{-2}=e^{2L}$. The images of $(1+\beta)^{-1}$ are $(1+v)^{-1}$, $(1+\beta)^{-1}$ and $-w^{-1}$, each twice. The two embeddings that send $(1+\beta)^{-1}$ to $-w^{-1}$ each give a factor $w^{-1}$ in the height product. Each of the other four factors equals $1$. Hence $H_F((1+\beta)^{-1})=w^{-2}=e^{2B}$. With $\ell_t=2(EL+AB)/R_t$, submultiplicativity and~\eqref{eq:exponents} give
    \begin{equation}\label{eq:height}
        \log H_F(\xi)\leq 2pL+2qB
        < j_t\ell_t \log s+\frac{48j_t(L+B)}{s\log t}.
    \end{equation}
    The bounds $L+B<4\log t$, $j_t\leq t/3$ and $s>500t$ give
    \[
        \frac{48j_t(L+B)}{s\log t}<\frac{48(t/3)(4\log t)}{500t\log t}=0.128.
    \]
    Combining~\eqref{eq:small-factor} and~\eqref{eq:height}, we obtain
    \begin{equation}\label{eq:normbound}
        1\leq|\Nm_{F/\Q}(\xi-1)|\leq|\xi-1|\,2^5 H_F(\xi)<512e^{0.128}s^{j_t\ell_t-1}.
    \end{equation}
    In view of~\eqref{eq:normbound}, it suffices to prove that $1-j_t\ell_t>0.38$ and $\log s>17$. For the first bound, write $\rho_1=A/L$ and $\rho_2=E/B$. Since $R_t=LB-AE>0$, we have $\rho_1\rho_2<1$ and $\ell_t=2(\rho_1+\rho_2)/(1-\rho_1\rho_2)$. As $t$ increases, both $\rho_1$ and $\rho_2$ decrease. The same holds for $\ell_t$. For $t=3$, applying~\eqref{eq:log-series} at the endpoints in~\eqref{eq:small-intervals} gives $A_3/L_3<0.1454$ and $E_3/B_3<0.1563$, hence $\ell_3<0.62$. For integers $t$ with $3\leq t\leq500$, the identity $j_t=1$ gives $j_t\ell_t\leq\ell_3<0.62$. For integers $t>500$, both $\rho_1$ and $\rho_2$ are less than $1/(t\log t)$. Substitution gives $\ell_t<5/(t\log t)$ and $j_t\ell_t<5.05(\log t)/t<0.063$. In both cases $1-j_t\ell_t>1-0.62=0.38$.

    For the second bound,~\eqref{eq:exponents} gives $\log s>(q-0.015)R_t/(j_tA)$. For integers $t$ with $4\leq t\leq500$, $j_t=1$ and $R_t/A\geq R_4/A_4>17.4$. For integers $t>500$, $R_t/(j_tA)>1/A>t$. In both cases $q\geq1$ gives $\log s>17$. For $t=3$, combining $1.37<E/A<1.40$ from~\eqref{eq:smallbounds} with~\eqref{eq:exponents} gives $|p-(E/A)q|<0.015(1+E/A)<0.036$. If $q=1$, these bounds would imply $1<p<2$, contradicting the integrality of $p$. Thus $q\geq2$, giving $\log s>(2-0.015)\,10.8>21$.

    Since $512e^{0.128}<600$, $1-j_t\ell_t>0.38$, and $\log s>17$, the bound~\eqref{eq:normbound} gives
    \[
        1\leq|\Nm_{F/\Q}(\xi-1)|<600e^{-(1-j_t\ell_t)\log s}<600e^{-0.38\cdot17}<1.\qedhere
    \]
\end{proof}

\section{Exceptional units in cubic orders}\label{sec:orders}

Suppose that $u$ is an exceptional unit in a number field $K$. Since the monic minimal polynomials of $u$ and $1-u$ have constant terms $\pm1$, the inverses $u^{-1}$ and $(1-u)^{-1}$ lie in $\Z[u]=\Z[1-u]$. Therefore, every associate $v$ of $u$ belongs to $\Z[u]$, and interchanging $u$ and $v$ gives $\Z[v]=\Z[u]$. If the primitive exceptional units of $K$ form a single orbit represented by $u$, then an order $\mathcal R\subseteq\OK$ contains a primitive exceptional unit if and only if $\Z[u]\subseteq\mathcal R$. In that case $\mathcal R$ contains the whole orbit.

\begin{proof}[Proof of Corollary~\ref{cor:counts}]
    Each of the five discriminants in the statement occurs for exactly one cubic field up to isomorphism~\cite[\S\S B.3 and~B.4]{Cohen1993}. For a totally real non-Galois cubic field, Theorem~\ref{thm:main} gives either no exceptional units or one orbit of six. Suppose first that $K$ has negative discriminant. Nagell counted unordered pairs of units with sum one in these fields~\cite[\S1]{NagellType1970}. Counting both exceptional units in each pair gives twelve in the field of discriminant $-23$, six in the field of discriminant $-31$ and none in any other complex cubic field.

    Now suppose that $K$ is cyclic. In Komatsu's notation, write $\mathcal U_1(K)$ for the set of ordered pairs of units $(x,y)$ of $K$ satisfying $y-x=1$ and $\Q[x]=K$. Since $\Q[u-1]=\Q[u]=K$ for every exceptional unit $u$ of $K$, the map $u\mapsto(u-1,u)$ identifies the exceptional units of $K$ with $\mathcal U_1(K)$. For the fields of conductors $7,9,13,19$, Komatsu's lists for difference one~\cite[Theorem~5.1]{komatsu} consist of $7,3,2,2$ disjoint sets of six ordered pairs, respectively. This gives $42,18,12,12$ exceptional units in the four fields. The same theorem gives at most six in every other cyclic cubic field. A cyclic cubic field of conductor $c$ has discriminant $c^2$, giving the four positive discriminants in the statement.

    To prove the part about proper orders, suppose that an order $\mathcal R\subseteq\OK$ contains two distinct orbits. If $u$ represents either orbit, then $\Z[u]\subseteq\mathcal R$, so the additive index $[\OK:\mathcal R]$ divides $[\OK:\Z[u]]$. To prove $\mathcal R=\OK$, it suffices to show that one orbit generates $\OK$ or that the two generated orders have coprime indices.

    By Theorem~\ref{thm:main}, $K$ is cyclic or has negative discriminant. If one orbit has a representative with norm pair $(1,-1)$, write $t\geq-1$ for its normalized integer parameter and choose a root $u\in\mathcal R$ of $f_t(X)$ in that orbit. If $t\geq3$, then $K=\Q[u]\simeq K_t$ would be totally real and non-Galois. Thus $-1\leq t\leq2$, and~\eqref{eq:cubic-disc} gives $\operatorname{disc}_X(f_t(X))\in\{-23,-31,49\}$. Since $\operatorname{disc}_X(f_t(X))=[\OK:\Z[u]]^2\operatorname{disc}(K)$, the squarefree discriminants $-23$ and $-31$ give $[\OK:\Z[u]]=1$. For $49$, an index greater than one would give field discriminant one, which is impossible for a cubic field. Thus $\mathcal R$ contains $\Z[u]=\OK$. It remains to consider the case in which both orbits have norm pair $(-1,-1)$.

    For an exceptional unit $u$ with norm pair $(-1,-1)$, choose $n\in\Z$ so that $g_n(X)$ is the minimal polynomial of $-u$, as in Section~\ref{sec:lattice}. The negatives of the three roots of $g_n(X)$ are $u,(1-u)^{-1},1-u^{-1}$. Their three inverses give the remaining associates and are the negatives of the roots of $g_{-n-3}(X)$, since $g_{-n-3}(X)=-X^3 g_n(1/X)$. Since exactly one of $n$ and $-n-3$ is at least $-1$, the orbit determines one normalized parameter. Conversely, the negatives of all three roots of $g_n(X)$ belong to a single orbit. Thus two orbits with the same normalized parameter coincide. If $c$ is the conductor of $K$, then $\operatorname{disc}_X(g_n(X))=(n^2+3n+9)^2$ and $\operatorname{disc}(K)=c^2$. Hence the orbit with parameter $n$ generates an order of index $(n^2+3n+9)/c$.

    Both representatives generate the cyclic field $K$, which is therefore the splitting field of both polynomials. By Hoshi's proof of Okazaki's theorem~\cite[Theorem~1.4]{hoshi}, the two distinct normalized parameters belong to one of the sets
    \[
        \{-1,5,12,1259\},\quad \{0,3,54\},\quad \{1,66\},\quad \{2,2389\}.
    \]
    The corresponding conductors are $7,9,13,19$, respectively. For these parameters, Ennola's Table~2.1 gives the indices of the orders generated by the roots~\cite[\S2]{Ennola1991}. For conductors $13$ and $19$, one of the two orders is maximal. For $c=7$ and $c=9$, it remains to consider pairs for which both generated orders are proper. For $c=7$, the parameters $5,12,1259$ give indices $7,27,61^3$, respectively. For $c=9$, the parameters $3,54$ give indices $3,7^3$, respectively. Within each list the indices are pairwise coprime. Since $[\OK:\mathcal R]$ divides the indices of both generated orders, $[\OK:\mathcal R]=1$ and $\mathcal R=\OK$.
\end{proof}

\begin{corollary}\label{cor:orders}
    Fix an integer $t\geq3$. Set $\mathcal R_t=\Z[\theta_t]$ and write $m_t=[\Ot:\mathcal R_t]$ for the additive index of $\mathcal R_t$ in $\Ot$. For each positive divisor $\kappa$ of $m_t$, the order $\mathcal R_t+\kappa\Ot$ has index $\kappa$ in $\Ot$, and its exceptional units are the six associates of $\theta_t$. These are all the orders in $K_t$ that contain exceptional units.
\end{corollary}
\begin{proof}
    By Theorem~\ref{thm:main}, the six associates of $\theta_t$ are all the exceptional units of $K_t$. Since each generates $\mathcal R_t$, an order $\mathcal R$ in $K_t$ contains an exceptional unit if and only if $\mathcal R_t\subseteq\mathcal R$.

    In Lemma~\ref{lem:regulator}, $j_t$ measures the index of $\gp{-1,\theta_t,\theta_t-1}$ in $\Ot^\times$. Ennola's integral basis formula uses the additive index $m_t=[\Ot:\mathcal R_t]$. He gives an integral basis $1,\theta_t,\omega$ of $\Ot$ with $m_t\omega-\theta_t^2\in\Z+\Z \theta_t$~\cite[Lemma~2]{Ennola2004}. Thus $1,\theta_t,m_t\omega$ form a $\Z$-basis of $\mathcal R_t$, and $\omega+\mathcal R_t$ generates the cyclic additive group $\Ot/\mathcal R_t$ of order $m_t$. For each $\kappa\mid m_t$, the unique subgroup of index $\kappa$ is generated by $\kappa(\omega+\mathcal R_t)$. Its preimage $\mathcal R_t+\kappa\Ot$ is a ring because $\kappa\Ot$ is an ideal of $\Ot$. Every intermediate order is the preimage of its additive image in $\Ot/\mathcal R_t$, so the list is complete.
\end{proof}

For a fixed integer $t\geq3$, the indices of orders in $K_t$ containing an exceptional unit are precisely the divisors of $m_t$. Which positive integers divide $m_t$ for at least one integer $t\geq3$?

\begin{corollary}\label{cor:indices}
    Fix a positive integer $\kappa$. The following conditions are equivalent.
    \begin{enumerate}
        \item For some integer $t\geq3$, there is an order $\mathcal R$ in $K_t$ with $[\Ot:\mathcal R]=\kappa$ that contains an exceptional unit.
        \item $49\nmid\kappa$ and, for every prime $p\ne7$ dividing $\kappa$, the congruence $(T^2+3T-1)^2\equiv32\pmod p$ has a solution.
    \end{enumerate}
    Each such index occurs in infinitely many pairwise nonisomorphic fields $K_t$.
\end{corollary}
\begin{proof}
    Fix an integer $t\geq3$. By Corollary~\ref{cor:orders}, $\Ot$ contains an order of index $\kappa$ with an exceptional unit if and only if $\kappa\mid m_t$. For a prime $p$ and a positive integer $n$, write $\operatorname{ord}_p(n)$ for the exponent of $p$ in $n$. If $p\ne7$ divides $\Delta(t)$, Ennola's ramification formula gives $\operatorname{ord}_p(\operatorname{disc}(K_t))\in\{0,1\}$~\cite[Proposition~3.1(i)]{Ennola1991}. If $p\nmid\Delta(t)$, the field discriminant is also prime to $p$. By~\eqref{eq:cubic-disc}, $\Delta(t)=m_t^2\operatorname{disc}(K_t)$. Taking $p$-adic valuations gives $\operatorname{ord}_p(\Delta(t))=2\operatorname{ord}_p(m_t)+\operatorname{ord}_p(\operatorname{disc}(K_t))$. Since $\operatorname{ord}_p(\operatorname{disc}(K_t))\in\{0,1\}$ for $p\ne7$, $\operatorname{ord}_p(m_t)=\lfloor \operatorname{ord}_p(\Delta(t))/2\rfloor$. At $p=7$, Ennola~\cite[Lemma~1]{Ennola2004} gives $\operatorname{ord}_7(m_t)=1$ if $t\equiv23\pmod{49}$ and $\operatorname{ord}_7(m_t)=0$ otherwise. Thus, if $\kappa\mid m_t$, then $49\nmid \kappa$ and $t$ is a root of $\Delta(T)$ modulo every prime $p\ne7$ dividing $\kappa$.

    Conversely, suppose that $49\nmid \kappa$ and the congruence $(T^2+3T-1)^2\equiv32\pmod p$ has a solution for every prime $p\ne7$ dividing $\kappa$. Since $\Delta(T)$ has no root modulo $2$, $\kappa$ is odd. The quartic polynomial $\Delta(T)=(T^2+3T-1)^2-32$ has discriminant $\operatorname{disc}_T(\Delta(T))=-2^{14}\cdot7^3$. For each prime $p\ne7$ dividing $\kappa$, set $r=\operatorname{ord}_p(\kappa)$. To obtain $p^r\mid m_t$, it suffices to impose $p^{2r}\mid\Delta(t)$. Since $p\nmid\operatorname{disc}_T(\Delta(T))$, every root of $\Delta(T)$ modulo $p$ is simple. For $p>7$, Louboutin~\cite[\S1]{Louboutin2021} notes that $\Delta(T)$ has the same number of roots modulo $p^2$ as modulo $p$. Here we choose a root modulo $p$ and lift it by Hensel's lemma to a root modulo $p^{2r}$. For every integer $t\geq3$ in the lifted class, $p^{2r}\mid\Delta(t)$ and hence $p^r\mid m_t$.

    If $7\mid \kappa$, then $\operatorname{ord}_7(\kappa)=1$ since $49\nmid \kappa$. The remaining requirement for $\kappa\mid m_t$ is $7\mid m_t$, which, by Ennola's formula for $\operatorname{ord}_7(m_t)$, is equivalent to $t\equiv23\pmod{49}$.

    The moduli $p^{2\operatorname{ord}_p(\kappa)}$ for the primes $p\mid \kappa$ are pairwise coprime and have product $\kappa^2$. The Chinese remainder theorem therefore gives one residue class modulo $\kappa^2$ satisfying all the chosen congruences (all integers if $\kappa=1$). Every integer $t\geq3$ in this class satisfies $\kappa\mid m_t$. There are infinitely many such $t$, and the corresponding fields $K_t$ are pairwise nonisomorphic by Theorem~\ref{thm:main}.
\end{proof}

For example, $\Delta(4139)=7^3\cdot23^2\cdot22063\cdot73417$ and $4139\equiv23\pmod{49}$. The local index formulas give $m_{4139}=7\cdot23=161$. By Corollary~\ref{cor:orders}, the orders in $K_{4139}$ with exceptional units have indices $1,7,23,161$.

\section{Primitive exceptional units in fields of unit rank two}\label{sec:rank-two}



Suppose that $K$ has unit rank two and signature $(r_1,r_2)$. By Dirichlet's unit theorem, $r_1+r_2=3$, so $K$ has three archimedean places and degree $d=[K:\Q]=3+r_2\leq6$. For each archimedean place $i$, choose a representative embedding $\sigma_i:K\hookrightarrow\mathbb C$ and write $d_i=1$ at a real place and $d_i=2$ at a complex place. For a unit $u\in\OK^\times$, write
\[
    \lambda_{K,i}(u)=d_i\log|\sigma_i(u)|,\qquad \Lambda_K(u)=(\lambda_{K,i}(u))_i.
\]
The coordinates sum to zero. With the embeddings ordered as in Section~\ref{sec:lattice}, we have $\Lambda_{K_t}=\Lambda_t$. In a fixed field $K$, write $\eta_i=\sigma_i(\eta)$ for $\eta\in K$ and $\lambda_i=\lambda_{K,i}$.

Write $h$ for the absolute logarithmic Weil height. For $\gamma\in K^\times$, set $h_K(\gamma)=d\,h(\gamma)$, even when $\gamma$ lies in a proper subfield of $K$. For a unit $\eta$ of $K$, write $H_K(\eta)$ for the relative multiplicative height in~\eqref{eq:relheight}, with the product taken over all embeddings of $K$ into $\mathbb C$. Thus
\begin{equation}\label{eq:scaled-height}
    h_K(\eta)=\log H_K(\eta)=\sum_i\max\{0,\lambda_i(\eta)\}.
\end{equation}

Here and in Section~\ref{sec:lenstra}, we label the three places relative to an exceptional unit $\gamma$ with $h_K(\gamma)\geq50$. We write $\infty$ and $0$ for the places where $\lambda_i(\gamma)$ is largest and smallest, respectively, and $1$ for the remaining place. Once the labels are chosen for $\gamma$, subscripts on other elements of $K$ refer to the same places.

\begin{lemma}\label{lem:rank-two-places}
    Let $\gamma$ be an exceptional unit with $h_K(\gamma)\geq50$. Both $\lambda_\infty(\gamma)$ and $-\lambda_0(\gamma)$ lie in $(h_K(\gamma)-1,h_K(\gamma)]$. At place $1$,
    \[
        \tfrac12 e^{-\lambda_\infty(\gamma)}\leq |1-\gamma_1|^{d_1}\leq2e^{-\lambda_\infty(\gamma)},\qquad |\lambda_1(\gamma)|\leq8e^{-\lambda_\infty(\gamma)/2}.
    \]
\end{lemma}
\begin{proof}
    Since the coordinates sum to zero, $\lambda_\infty(\gamma),-\lambda_0(\gamma)\geq h_K(\gamma)/2$. Thus $|\gamma_\infty|^{-1},|\gamma_0|\leq e^{-h_K(\gamma)/4}<1/16$. The norm of $1-\gamma$ gives
    \[
        |1-\gamma_1|^{d_1}=\frac{e^{-\lambda_\infty(\gamma)}}{|1-\gamma_\infty^{-1}|^{d_\infty}|1-\gamma_0|^{d_0}}.
    \]
    The two bases in the denominator lie between $15/16$ and $17/16$, with total exponent at most four. This gives the bounds for $|1-\gamma_1|^{d_1}$. Now $|1-\gamma_1|\leq2e^{-\lambda_\infty(\gamma)/d_1}$ and $\bigl|\log|\gamma_1|\bigr|\leq2|1-\gamma_1|$, hence $|\lambda_1(\gamma)|\leq8e^{-\lambda_\infty(\gamma)/2}<1$. By~\eqref{eq:scaled-height}, the larger of $\lambda_\infty(\gamma)$ and $-\lambda_0(\gamma)$ equals $h_K(\gamma)$, and the two differ by $|\lambda_1(\gamma)|<1$.
\end{proof}

Suppose that $h_K(\eta)\geq50$ for every associate $\eta$ of $\gamma$. At the places $\infty,0,1$, respectively, $\gamma$ is large, close to zero and close to one. Inversion interchanges the labels $0$ and $\infty$. At these same three places, $1-\gamma$ is large, close to one and close to zero, so complementation interchanges $0$ and $1$. These two transpositions give all six labelings. Each map in~\eqref{eq:orbit} changes $h_K$ by at most $d\log2$, since inversion preserves $h$, complementation changes $h$ by at most $\log2$, and each map uses at most one complementation. For the last map, use $\gamma/(\gamma-1)=(1-\gamma^{-1})^{-1}$.

\begin{lemma}\label{lem:nearest-power}
    Suppose that $a,b$ are exceptional units that give the same labels to the three places. Write $A=\lambda_\infty(a)$ and $B=\lambda_\infty(b)$, and assume that $50\leq A\leq B$. Take $n$ to be a nearest integer to $B/A$. If $n\leq e^{A/8}$, then $a=b$.
\end{lemma}
\begin{proof}
    Set $q=b/a^n$. Since $n$ is a nearest integer to $B/A$, it minimizes $|B-kA|$ over $k\in\Z$, giving $|\lambda_\infty(q)|=|B-nA|\leq A/2$. We will use the place where $a$ and $b$ are close to $1$ to show that $\Nm_{K/\Q}(1-q)=0$. At that place Lemma~\ref{lem:rank-two-places} gives $|\lambda_1(q)|\leq8(1+n)e^{-A/2}<1$. Since the coordinates sum to zero, $h_K(q)\leq|\lambda_\infty(q)|+|\lambda_1(q)|\leq A/2+1$.

    Write $\tau=|a_1-1|$. By Lemma~\ref{lem:rank-two-places}, $\tau\leq2e^{-A/d_1}$, so $n\tau\leq2e^{-3A/8}<1/4$. Since $B/A\geq1$, we have $n\geq1$. For integers $k$ with $1\leq k\leq n$, the geometric sum gives $|a_1^k-1|\leq k\tau(1+\tau)^{k-1}\leq n\tau e^{n\tau}<2n\tau$. Also $|a_1|^n\geq(1-\tau)^n\geq1-n\tau>3/4$, giving $|a_1|^{-n}<4/3$. Together with $|b_1-1|\leq2e^{-B/d_1}$, these bounds give $|1-q_1|=|a_1^n-b_1|/|a_1|^n\leq12n e^{-A/d_1}$. At the other two places use $|1-q_i|\leq2\max\{1,|q_i|\}$. Multiplying over the three places gives
    \begin{align*}
        |\Nm_{K/\Q}(1-q)| & \leq (12n e^{-A/d_1})^{d_1}\,2^{d-d_1}e^{h_K(q)}  \\
                          & \leq 2^6(12n)^2 e^{-A+h_K(q)}\leq9216e^{1-A/4}<1.
    \end{align*}
    This norm is an integer. Hence $q=1$, $b=a^n$ and $B=nA$. If $n\geq2$, the upper bound for $|1-b_1|$ and the lower bound for $|1-a_1|$ from Lemma~\ref{lem:rank-two-places} give $|b_1-1|/|a_1-1|\leq4e^{-(B-A)/d_1}<1$. For $0\leq k<n$, the inequality $|a_1^k-1|<1/2$ gives $\operatorname{Re}(a_1^k)>1/2$. Thus $(b_1-1)/(a_1-1)=1+a_1+\cdots+a_1^{n-1}$ has real part greater than $n/2$, contradicting the bound on its absolute value. Thus $n=1$ and $a=b$.
\end{proof}

To bound the height of a second primitive exceptional unit, we use Bugeaud and Gy{\H{o}}ry's estimate for the ordinary unit equation~\cite[\S2]{BugeaudGyory1996}. Write $R_K$ for the regulator of $K$. For an exceptional unit $u$ of $K$, we apply their estimate to $u+(1-u)=1$, taking all three archimedean places of $K$ and no finite places. Both coefficients have multiplicative height $1$, so we may take the coefficient-height bound to be $e$. Taking logarithms gives
\begin{equation}\label{eq:unit-height}
    \max\{h(u),h(1-u)\}\ll R_K\max\{1,\log R_K\}.
\end{equation}
For nontorsion $\alpha\in K^\times$, Bugeaud and Gy{\H{o}}ry give a positive lower bound $\delta_K$ for $d\,h(\alpha)$ that depends only on $d$~\cite[\S3]{BugeaudGyory1996}. Since $3\leq d\leq6$, the implied constant is absolute.

Niklasch records the bounds $C_2(4,2)\geq6$ and $C_2(5,2)\geq6$. He suggests obtaining the same lower bound in degree six by taking cubic extensions of a fixed imaginary quadratic field~\cite[\S5]{Niklasch1997}. For integers $a\geq2$, Niklasch and Smart~\cite{NiklaschSmart1998} studied the quartic fields of signature $(2,1)$ defined by $X^4+aX^3+X^2+aX-1$. They showed that an explicit subgroup of finite index in the unit group contains exactly one orbit of exceptional units. We give families in all four degrees. We shall show that, apart from finitely many isomorphism classes, a field of unit rank two has at most six primitive exceptional units in its full ring of integers.

\begin{lemma}\label{lem:rank-two-families}
    For each $d\in\{3,4,5,6\}$, there are infinitely many pairwise nonisomorphic number fields of degree $d$ and unit rank two whose rings of integers contain a primitive exceptional unit.
\end{lemma}
\begin{proof}
    In degree three, the totally real fields $K_t=\Q[\theta_t]$ are pairwise nonisomorphic for $t\geq3$ by Theorem~\ref{thm:main}. Their generators $\theta_t$ are exceptional units since $f_t(0)=f_t(1)=-1$.

    In degree four, fix an integer $k\geq5$ and take $b$ to be the larger root of $X^2-kX+1$. The discriminant $k^2-4$ lies strictly between $(k-1)^2$ and $k^2$. Hence $\Q[b]$ is real quadratic. Its two embeddings send $b$ to $b>4$ and $b^{-1}<1/4$. The discriminant $1-4b$ of $X^2-X+b$ is therefore negative at one real place and positive at the other. The quadratic is irreducible over $\Q[b]$, and adjoining a root $u$ gives signature $(2,1)$.

    In degree five, fix a positive even integer $k$ and consider the quintic
    \[
        G_k(X)=X^5-X^2+1+kX^2(X-1)^2.
    \]
    The reduction of $G_k$ modulo $2$ is $X^5+X^2+1$. It has no root in $\mathbb F_2$ and has remainder $1$ modulo $X^2+X+1$, the only monic irreducible quadratic over $\mathbb F_2$. A reducible quintic would have a factor of degree at most two. Thus $G_k$ is irreducible. For $0\leq x<1$, we have $1-x^2>0$, and for $x\geq1$, we have $x^5\geq x^2$. Hence $G_k(x)>0$ for $x\geq0$. To count the negative roots, substitute $X=-x$ with $x>0$. The coefficients of $G_k(-x)=-x^5+kx^4+2kx^3+(k-1)x^2+1$ have exactly one sign change. Descartes' rule gives one negative real root of $G_k$, hence signature $(1,2)$. Since $G_k(0)=G_k(1)=1$, each root $u$ is a primitive exceptional unit of $\Q[u]$.

    In degree six, fix an integer $k\geq1$ and take $b$ to be the real root of $X^3-kX^2-1$. The cubic has no rational root and has discriminant $-4k^3-27<0$. Its unique real root exceeds $k$, since the polynomial takes the value $-1$ at $k$. Thus $1-4b$ is negative at the only real place of $\Q[b]$. Adjoining a root $u$ of $X^2-X+b$ gives a quadratic extension of $\Q[b]$ with no real place, hence signature $(0,3)$.

    In the quartic and sextic families, $b=u(1-u)$ implies $\Q[b,u]=\Q[u]$. The two roots $u,1-u$ are algebraic integers, and $\Nm_{\Q[u]/\Q[b]}(u)=u(1-u)=b$. Since the monic minimal polynomial of $b$ has constant term $\pm1$, their product is a unit. Thus $u$ is a primitive exceptional unit in both constructions.

    In a fixed field of unit rank two, equation~\eqref{eq:unit-height} and Northcott's theorem~\cite[Theorem~1.6.8]{BombieriGubler2006} give only finitely many exceptional units $u$ and hence only finitely many values $u(1-u)$. In the quintic family, the minimal polynomials of $u$ are distinct as $k$ varies. In each of the quartic and sextic families, the same holds for the minimal polynomials of $b=u(1-u)$. Each field isomorphism class therefore occurs for only finitely many values of $k$ in each of these three families. Since each parameter ranges over an infinite set, the lemma follows.
\end{proof}

\begin{proof}[Proof of Theorem~\ref{thm:rank-two}]
    Suppose the finiteness statement fails. Choose a sequence of pairwise nonisomorphic fields of unit rank two and, in each field, two distinct orbits of primitive exceptional units. Each associate in either orbit generates the field. Since the degrees are at most six, Northcott's theorem implies that the least absolute logarithmic height among the twelve associates tends to infinity along the sequence. After discarding finitely many fields, we may assume that in each remaining field $K$ we have $h_K(\eta)>51$ for all twelve associates $\eta$. Choose representatives $a,b$ from the two orbits with matching place labels. By Lemma~\ref{lem:rank-two-places}, we may order them so that $50<A=\lambda_\infty(a)\leq\lambda_\infty(b)=B$.

    Retain the coordinates at $\infty,1$ in the logarithmic vectors of $a,1-a$. The resulting two columns have determinant $-A^2+O(A)$. Indeed, Lemma~\ref{lem:rank-two-places} gives $\lambda_1(a)=O(e^{-A/2})$ and $\lambda_1(1-a)=-A+O(1)$, while $\lambda_\infty(1-a)=A+d_\infty\log|1-a_\infty^{-1}|=A+O(1)$. The projected unit lattice has covolume $R_K$ by Dirichlet's unit theorem. For large $A$, the two columns therefore span a sublattice of finite index. Their determinant is a nonzero integer multiple of $R_K$, so $R_K\ll A^2$. By~\eqref{eq:unit-height}, $B\leq h_K(b)=d\,h(b)\ll A^2\log A$. Thus a nearest integer to $B/A$ is $O(A\log A)$ and is eventually less than $e^{A/8}$. Lemma~\ref{lem:nearest-power} now gives $a=b$, contrary to the choice of distinct orbits.

    In each degree $d=3,4,5,6$, Lemma~\ref{lem:rank-two-families} gives infinitely many pairwise nonisomorphic fields with a primitive exceptional unit. The first part of the theorem shows that only finitely many of these fields have a second primitive orbit. Each orbit has six members by~\eqref{eq:orbit}, since a primitive unit has degree $d\geq3$. Thus infinitely many fields have exactly six primitive exceptional units, proving $C_2(d,2)=6$.
\end{proof}

\section{The Lenstra constant in unit rank at most two}\label{sec:lenstra}

We call an exceptional set \emph{normalized} if it contains $0$ and $1$. Given distinct elements $a,b$ of an exceptional set, the map $x\mapsto(x-a)/(b-a)$ sends $a,b$ to $0,1$. The difference of the images of distinct $x,y$ is $(x-y)/(b-a)$, again a unit. Every element other than $0,1$ of a normalized exceptional set is an exceptional unit.

If $F\subseteq K$, then $F\cap\OK^\times=\mathcal O_F^\times$, since a unit and its inverse are both integral. Thus a subset of $\mathcal O_F$ is exceptional in $F$ if and only if it is exceptional in $K$. In particular, $M(F)\leq M(K)$.

\begin{lemma}\label{lem:low-rank-exceptional}
    In a fixed algebraic closure $\overline{\Q}$, write $\mathcal E_{\leq1}$ for the set of exceptional units belonging to number fields of unit rank at most one. Every $u\in\mathcal E_{\leq1}$ satisfies $h(u)\leq2\log2$, and $\mathcal E_{\leq1}$ is finite.
\end{lemma}
\begin{proof}
    Such a field has at most two archimedean places and degree at most four. For any conjugate $z$ of $u$, at most one of $z,1-z,z^{-1}$ has modulus below $1/2$. Indeed, if $|z|<1/2$ or $|z|>2$, then $|1-z|>1/2$.

    Each place excludes at most one choice, and there are at most two places to consider. Hence some $y\in\{u,1-u,u^{-1}\}$ has modulus at least $1/2$ at every archimedean place. Since $y$ is a unit, $h(y)=h(y^{-1})\leq\log2$. The inequality $h(1-y)\leq h(y)+\log2$ gives $h(u)\leq2\log2$ in all three cases. Finiteness follows from Northcott's theorem~\cite[Theorem~1.6.8]{BombieriGubler2006}.
\end{proof}

In the next two lemmas we use the place labels of Section~\ref{sec:rank-two} and measure heights in the ambient field $K$. For $d=[K:\Q]$ and $\eta\in K^\times$, we therefore use $h_K(\eta)=d\,h(\eta)$ even when $\eta$ lies in a proper subfield.

\begin{lemma}\label{lem:unit-difference}
    Let $0,1,u,v$ be four distinct elements of an exceptional set in a field $K$ of unit rank two. If $h_K(v)\geq56$, then $h_K(v)\leq2h_K(u)+10$.
\end{lemma}
\begin{proof}
    Suppose $h_K(v)>2h_K(u)+10$. At the places labeled for $v$, Lemma~\ref{lem:rank-two-places} gives $\lambda_\infty(v),-\lambda_0(v)\geq h_K(v)-1$ and $\lambda_1(1-v)\leq-h_K(v)+2$. Since $|\lambda_i(\eta)|\leq h_K(\eta)$ for any unit $\eta$, both $\lambda_\infty(v)-\lambda_\infty(u)$ and $\lambda_0(u)-\lambda_0(v)$ are at least $h_K(v)-1-h_K(u)>2\log2$. As $d_i\leq2$, we have $|v_\infty|>2|u_\infty|$ and $|u_0|>2|v_0|$. At place $1$, the weighted logarithm of $|1-u_1|/|1-v_1|$ is at least $h_K(v)-2-h_K(1-u)>2\log2$, since $h_K(1-u)\leq h_K(u)+d\log2$ and $d\leq6$. Thus $|1-u_1|>2|1-v_1|$. Writing $v_1-u_1=(1-u_1)-(1-v_1)$ at place $1$ and applying the reverse triangle inequality at all three places gives
    \begin{align*}
        1=|\Nm_{K/\Q}(v-u)| & \geq 2^{-d}|v_\infty|^{d_\infty}|u_0|^{d_0}|1-u_1|^{d_1} \\
                            & \geq 2^{-d}\exp\bigl(h_K(v)-1-h_K(u)-h_K(1-u)\bigr)>1,
    \end{align*}
    since $1+2d\log2<10$.
\end{proof}

\begin{lemma}\label{lem:primitive-vertex}
    Suppose that $K$ is a number field of unit rank two and that every proper subfield of $K$ has unit rank at most one. If a normalized exceptional set with at least four elements contains a primitive element, then $K$ contains a primitive exceptional unit $\gamma$ with $h_K(\gamma)\leq56$. In particular, $\log|\operatorname{disc}(K)|<581$.
\end{lemma}
\begin{proof}
    Choose distinct members $0,1,u,v$ with $u$ primitive. Write $w=u/v$. Both $1-w=(v-u)/v$ and $u-w=w(v-1)$ are units. Hence $0,1,u,w$ also form an exceptional set~\cite[\S2.3]{LeutbecherMartinet1982}. Suppose that $h_K(\gamma)>56$ for every primitive exceptional unit $\gamma$ of $K$. If $\eta\in\{v,w\}$ were imprimitive, Lemma~\ref{lem:low-rank-exceptional} applied in $\Q[\eta]$ would give $h(\eta)\leq2\log2$. Measured in $K$, this gives $h_K(\eta)=d\,h(\eta)\leq2d\log2$. Since $h_K(u)>56$, Lemma~\ref{lem:unit-difference} gives $h_K(u)\leq2h_K(\eta)+10\leq4d\log2+10<56$, a contradiction. Thus both factors of $u=vw$ are primitive.

    For each $\eta\in\{v,w\}$, Lemma~\ref{lem:unit-difference} gives $\max\{h_K(u),h_K(\eta)\}\leq2\min\{h_K(u),h_K(\eta)\}+10$. Now choose associates of $u,\eta$ with matching labels. By primitivity, the two associates also have heights greater than $56$ in $K$. Each height changes by at most $d\log2$, so the maximum can rise by at most $d\log2$ and twice the minimum can fall by at most $2d\log2$. Write $A$ and $B$ for the weighted logarithms of the two associates at $\infty$, ordered so that $A\leq B$. By Lemma~\ref{lem:rank-two-places}, we have $A>55$ and $B\leq2(A+1)+10+3d\log2<5A/2$. A nearest integer to $B/A$ is $1$ or $2$, and Lemma~\ref{lem:nearest-power} identifies the two associates. Consequently, there are two maps $\psi_1,\psi_2$ in~\eqref{eq:orbit}, possibly equal, such that $v=\psi_1(u)$ and $w=\psi_2(u)$.

    Since $u=vw$, we have $u=\psi_1(u)\psi_2(u)$. At $X=2$, the six maps take values in $\{-1,1/2,2\}$, and no product of two of these values equals $2$. Clearing denominators in $X-\psi_1(X)\psi_2(X)$ gives a nonzero integer polynomial of degree at most three. Its coefficients have absolute sum at most $2^2+2^2=8$, since each numerator and denominator in~\eqref{eq:orbit} has coefficient absolute sum at most two. Since $u$ generates $K$, the polynomial relation gives $d\leq3$. A field of unit rank two has at least three archimedean places, so $d=3$. Cauchy's root bound gives $|\sigma_i(u)|\leq9$ at every place, hence $h_K(u)\leq3\log9<56$, a contradiction.

    Choose a primitive exceptional unit $\gamma$ with $h_K(\gamma)\leq56$. The field discriminant divides the discriminant of the minimal polynomial of $\gamma$. For two conjugates $z,z'$ of $\gamma$, we have $|z-z'|\leq2\max\{1,|z|\}\max\{1,|z'|\}$. In the product of the squared bounds, each conjugate occurs in $d-1$ pairs. Hence
    \[
        \log|\operatorname{disc}(K)|\leq d(d-1)\log2+2(d-1)h_K(\gamma)\leq30\log2+560<581. \qedhere
    \]
\end{proof}

\begin{proof}[Proof of Theorem~\ref{thm:lenstra}]
    For quadratic fields and cubics of signature $(1,1)$, Lenstra~\cite[(3.9) and~(3.10)]{Lenstra1977} deduces from Nagell's classification that $M(\Q[\sqrt5])=4$, $M(F_{-23})=5$ and $M(K)\leq3$ otherwise. For totally real cubics, Martinet's theorem gives $M(F_{49})=7$ and $M(K)\leq3$ otherwise~\cite{Martinet2013Erratum}. Since $M(\Q)=2$, this proves the statement in degrees at most three.

    Suppose $[K:\Q]\geq4$. The rank bound gives $[K:\Q]\leq6$, so every nontrivial proper subfield is quadratic or cubic. If $K$ has a proper subfield $F$ of unit rank two, then $F$ is totally real cubic, $[K:F]=2$ and $K$ has signature $(0,3)$. Thus $K$ is a sextic CM-field, that is, a totally imaginary quadratic extension of the totally real field $F$. By Leutbecher and Martinet~\cite[\S6.1.4]{LeutbecherMartinet1982}, either $M(K)=M(F)$ or $M(K)=3$ and $M(F)=2$. Thus, if $M(K)\geq4$, then $M(K)=M(F)$, and the totally real cubic case gives $F\simeq F_{49}$ and $M(K)=7$. If $M(K)\leq3$, monotonicity excludes $F_{49}$, $F_{-23}$ and $\Q[\sqrt5]$ as subfields of $K$, since their Lenstra constants are $7,5,4$, respectively.

    Now suppose $K$ has no proper subfield of unit rank two. If $M(K)\geq4$, choose a normalized exceptional set $S$ of size $M(K)$. If $S$ contains a primitive element, Lemma~\ref{lem:primitive-vertex} in rank two or Lemma~\ref{lem:low-rank-exceptional} in lower rank gives a primitive exceptional unit of bounded height. By Northcott's theorem, only finitely many field classes arise in this way.

    Suppose that $S$ has no primitive element. Choose an embedding of $K$ into $\overline{\Q}$ and write $F=\Q[S]$ for the field generated by $S$. Each element of $S\setminus\{0,1\}$ lies in $\mathcal E_{\leq1}$. Thus $S$ is a subset of the finite set $\{0,1\}\cup\mathcal E_{\leq1}$, so only finitely many fields $F$ arise. After excluding these isomorphism classes as possible $K$, we have $F\subsetneq K$. Since $S$ is exceptional in $\mathcal O_F$, monotonicity gives $M(K)=|S|\leq M(F)\leq M(K)$.

    Thus, outside finitely many isomorphism classes, $M(K)\geq4$ implies that $K$ contains a subfield $F$ isomorphic to $F_{49}$, $F_{-23}$, or $\Q[\sqrt5]$, with $M(K)=M(F)$. Each inclusion gives the corresponding lower bound on $M(K)$. The two cubic fields have compositum of degree nine, since $F_{49}$ is cyclic and $F_{-23}$ is non-Galois. The composita of $\Q[\sqrt5]$ with $F_{49}$ and $F_{-23}$ have signatures $(6,0)$ and $(2,2)$, respectively. Each has unit rank greater than two. Thus at most one of the three distinguished subfields can occur in $K$, which proves the theorem.
\end{proof}

\filbreak
\section*{Use of generative AI}

The author did not use AI in conceiving this work or in the research and writing that led to the original draft. Before posting the first version of the preprint online, the author used generative AI extensively to polish the prose and translate some passages into English, which is not the author's first language.

ChatGPT (GPT-6) was used both for language editing and for a preliminary check of the mathematical arguments. The author has carefully reviewed all of ChatGPT's output and takes full responsibility for the contents of this article.

\bibliographystyle{alpha}
\begingroup
\raggedright
\bibliography{references}
\endgroup
\end{document}